\documentclass[3p,12pt,times]{elsarticle}
\usepackage{amsfonts,mathrsfs,amsmath,amsthm,amssymb}
\usepackage{tikz,array,enumitem}
\usepackage[colorlinks]{hyperref}

\newtheorem{thm}{Theorem}[section]
\newtheorem{lemma}[thm]{Lemma}

\newtheorem{prop}[thm]{Proposition}
\newtheorem{Def}[thm]{Definition}

\newcommand{\mr}[1]{\mathscr{#1}}
\def\A{\mr{A}}
\def\H{\mathcal{H}}
\def\V{\mathcal{V}}
\def\R{\mathbb{R}}

\def\pt{\partial_t}
\def\ptt{\partial_{tt}}
\newcommand{\td}{\,\mathrm{d}}

\numberwithin{equation}{section}

\begin{document}
\begin{frontmatter}

  \title{A strong global attractor for a wave equation with nonlinear damping and supercubic nonlinearity}

  \author{Cuncai Liu}
  \author{Fengjuan Meng}
  \author{Chang Zhang}

  \address{School of Mathematics and Physics, Jiangsu University of Technology, Changzhou, 213001, China}

  \cortext[cor1]{Corresponding author.\\
    E-mails: liucc@jsut.edu.cn(C.Liu), fjmeng@jsut.edu.cn(F.Meng), chzhnju@126.com(C.Zhang).\\
    This work was supported by the NSFC (12026431, 12326365, 12442050), Jiangsu 333 Project, QingLan Project of Jiangsu Province and Zhongwu Young Innovative Talents Support Program.}
  \begin{abstract}
    We prove the existence of a strong global attractor for a wave equation with nonlinear damping $g(u_t)$ and nonlinearity $f(u)$ in a smooth bounded domain $\Omega\subset\R^3$.
    We assume that $g'(s)$ is comparable to $1+|s|^{m-1}$, where $1<m\le5$, and that $f$ satisfies dissipativity and growth conditions with exponent $2\le p\le\min\{5,3m\}$, allowing supercubic and quintic nonlinearities.
    Weighted time differences yield a distributional energy balance for the time-differentiated equation. Combining this balance with a truncated test of the same equation gives the strong energy equality.
    We then establish asymptotic compactness by the energy method and prove that the global attractor in $H^1_0(\Omega)\times L^2(\Omega)$ is also the global attractor in $(H^2(\Omega)\cap H^1_0(\Omega))\times H^1_0(\Omega)$.
  \end{abstract}


\end{frontmatter}
\section{Introduction}
This paper is concerned with the wave equation with nonlinear damping
\begin{equation}\label{eq:wave-equation}
  \begin{cases}
    u_{tt}+g(u_t)-\Delta u+f(u)=\phi,    & (t,x)\in\R_+\times\Omega,         \\
    u(0,x)=u_0(x),\quad u_t(0,x)=u_1(x), & x\in\Omega,                       \\
    u(t,x)=0,                            & (t,x)\in\R_+\times\partial\Omega,
  \end{cases}
\end{equation}
where $\Omega\subset\R^3$ is a bounded domain with smooth boundary, and the external force $\phi\in L^2(\Omega)$ is independent of time.
We study the dynamics in the energy space $\H=H^1_0(\Omega)\times L^2(\Omega)$ and the strong phase space $\V=(H^2(\Omega)\cap H^1_0(\Omega))\times H^1_0(\Omega)$.
Our aim is to establish the existence of a global attractor in $\V$.

We impose the following assumptions on the damping function $g$ and the nonlinearity $f$.
\begin{itemize}
  \item[({\bf G})] The function $g\in C^1(\R)$ satisfies $g(0)=0$ and, for some $1<m\le5$ and constants $c_*,C_*>0$,
    \begin{equation*}\label{G1}
      c_*(1+|s|^{m-1})\le g'(s)\le C_*(1+|s|^{m-1}),\qquad s\in\R.\tag{G}
    \end{equation*}
  \item[({\bf F})] The function $f\in C^2(\R)$ satisfies $f(0)=f'(0)=0$ and the growth condition
    \begin{equation*}\label{F1}
      |f''(s)|\le c(1+|s|^{p-2}),\qquad 2\le p\le\min\{5,3m\},\quad s\in\R,\tag{F1}
    \end{equation*}
    together with the dissipativity condition
    \begin{equation*}\label{F2}
      \varliminf_{|s|\to\infty}\frac{f(s)}s>-\lambda,\tag{F2}
    \end{equation*}
    where $0<\lambda<\lambda_1$ and $\lambda_1$ is the first eigenvalue of $-\Delta$ with homogeneous Dirichlet boundary condition on $\Omega$.
    In addition, for every $\omega>0$, there exists $C_\omega>0$ such that
    \begin{equation*}\label{F3}
      f'(s)\ge-\omega s^4-C_\omega,\qquad s\in\R.\tag{F3}
    \end{equation*}
\end{itemize}

Notice that \eqref{G1} implies that $g$ is strictly increasing. Integrating this inequality from zero to $s$, we obtain
\begin{equation}\label{eq:damping-growth}
  c_*\left(|s|+\frac{|s|^m}{m}\right)\le |g(s)|
  \le C_*\left(|s|+\frac{|s|^m}{m}\right),\qquad s\in\R.
\end{equation}
Since $m-1\le2(m+1)/3$ for $m\le5$, it follows that
\begin{equation}\label{eq:damping-derivative-growth}
  0<c_*\le g'(s)\le C(1+g(s)s)^{2/3}\le C(1+|s|^4),\qquad s\in\R.
\end{equation}
Moreover,
\begin{equation}\label{eq:damping-coercivity}
  c_*s^2\le g(s)s,\qquad |s|^{m+1}\le Cg(s)s,\qquad s\in\R.
\end{equation}
These are the damping estimates used in \cite{Liu26}.
Condition \eqref{F3} is equivalent to
\[
  \varliminf_{|s|\to\infty}\frac{f'(s)}{s^4}\ge0.
\]
When $p<5$, it follows directly from \eqref{F1}, since $|f'(s)|\le C(1+|s|^{p-1})$ and $p-1<4$. Thus \eqref{F3} imposes an additional restriction only in the case $p=5$.

The theory of attractors for damped wave equations has developed through the study of dissipativity, asymptotic compactness, regularity and finite dimensionality; see \cite{babin92,hale88,haraux87,temam97} for the general background.
For nonlinear velocity damping, these questions are closely linked to well-posedness and to the balance between the growth of $g$ and that of $f$.
In three dimensions, cubic growth is a threshold for the usual energy-space estimates on the source term, whereas quintic growth corresponds to the critical Sobolev embedding $H^1_0(\Omega)\hookrightarrow L^6(\Omega)$ for the potential energy.
These two thresholds lead to different difficulties in the analysis.

Early existence results relied on monotonicity of the damping. Lions and Strauss \cite{Lions65} established weak solutions for three-dimensional problems when the damping growth controls the source growth.
Feireisl \cite{feireisl95_nldamp} subsequently treated the more general condition
\begin{equation*}\label{eq:general-damping-growth}
  c_1(|s|^r-c_2)\le |g(s)|\le c_3(1+|s|^m), \qquad 1\le r\le m<5,\tag{G1$^{\prime}$}
\end{equation*}
and obtained well-posedness and a global attractor for $p<6r/(r+1)$ under the accompanying assumptions on the source.
The use of limits of strong solutions accommodates damping whose upper and lower growth exponents differ.

Raugel \cite{rau92} obtained a global attractor under a sufficiently large lower bound on $g'$ and an appropriate upper growth bound.
Chueshov and Lasiecka \cite{chueshov04} studied the existence, regularity and dimension of attractors for second-order equations with nonlinear damping, including the three-dimensional wave equation with subcubic sources and suitable cubic cases.
Their monograph \cite{chueshov08} provides a general framework for this class of problems.
For cubic and subcubic sources, Sun, Yang and Zhong \cite{sun06} established global attractors by asymptotic a priori estimates, while Nakao \cite{nakao06} studied absorption and attractors for nonlinear dissipative terms.
Khanmamedov \cite{khanmamedov06} treated critical growth in both the damping and the source, using a compensated compactness approach related to \cite{Khanmamedov06_karman}.

The next issue is the regularity of the attractor and its relation to the dynamics of strong solutions.
In two dimensions, Lasiecka and Ruzmaikina \cite{la02} established regularity and finite dimensionality of attractors for wave equations with nonlinear dissipation.
Khanmamedov \cite{khanmamedov09} studied the semigroup directly in $(H^2(\Omega)\cap H^1_0(\Omega))\times H^1_0(\Omega)$: a bounded absorbing set was obtained there, and additional assumptions yielded a global attractor in that space.
In three dimensions, Chueshov and Lasiecka \cite{chueshov04} proved higher-order boundedness of the attractor in a subcubic setting.
Khanmamedov \cite{khanmamedov10} subsequently developed a finite cut-off and decomposition method to establish the corresponding regularity for cubic sources and damping of growth up to the fifth power, under the hypotheses of that work.
Related regularity questions also arise for displacement-dependent damping \cite{Khanmamedov10-dis}, whose structure differs from the velocity damping considered here.

Passing from cubic to supercubic sources requires additional space-time estimates.
For linear frictional damping, Strichartz estimates provide such information; an early application to damped wave equations with higher-growth sources can be found in \cite{feireisl95}.
For nonlinear velocity damping, the available integrability of $g(u_t)$ makes a direct use of the same argument more difficult.
Todorova and Yordanov \cite{todorova15} instead used nonlinear test functions to reveal a regularizing effect of the damping and obtain additional space-time estimates in the whole space.

In \cite{Liu26}, we combined the dissipation estimate
\[
  \int_0^{+\infty}\!\int_\Omega g(u_t)u_t\td x\td t<+\infty
\]
with nonlinear test functions to establish well-posedness of weaksolutions for problem \eqref{eq:wave-equation} under Assumptions {\rm({\bf G})} and {\rm({\bf F})}.
We also obtained a global attractor in $\H$ and proved that it is bounded in $\V$.
This leaves open whether the same attractor is compact in $\V$ and attracts every bounded subset of $\V$ in the $\V$ norm.

The present paper addresses this question. A central difficulty in establishing asymptotic compactness in $\V$
is to justify the higher-order energy equalities. Writing $v=u_t$, the time-differentiated equation takes the form
\[
  v_{tt}-\Delta v+g'(v)v_t+f'(u)v=0.
\]
The estimates available at positive times give
\[
  v_t\in L^\infty(J;L^2(\Omega)),\qquad g'(v)v_t\in L^2(J;L^{6/5}(\Omega)),
\]
on compact intervals $J\Subset(0,\infty)$, but do not directly justify testing the equation with $v_t$. Although the weighted dissipation $g'(v)|v_t|^2$ is integrable, this
integrability alone does not make $v_t$ an admissible test function. A suitable approximation is therefore needed to establish the
differentiated energy balance.

We use the weighted time-difference argument from \cite{Liu_displacement}, where the damping depends on the displacement:
\begin{equation}\label{eq:liu-displacement}
  u_{tt}-\Delta u+\sigma(u)u_t+f(u)=\phi, \qquad u|_{\partial\Omega}=0.
\end{equation}
In that setting, the energy equality is proved at the level of weak solutions using a transform whose derivative is $\sqrt{\sigma}$.
Under the scale-comparison condition
\begin{equation}\label{eq:liu-scale}
  \sigma(r)\le C_{\rm sc}\sigma(s) \quad\text{whenever }|r|\le2|s|,
\end{equation}
that work establishes a chord estimate and the weighted convergence
\[
  \sqrt{\sigma(u)}\,D_h u\longrightarrow\sqrt{\sigma(u)}\, u_t  \quad\text{strongly in }L^2(J\times\Omega) \quad \text{as} \quad h\searrow 0.
\]
Here $D_h$ denotes the centered time difference. This convergence permits passage to the limit in the damping term in the proof of the energy equality.

The differentiated equation in the present paper has the same damping structure, with $\sigma=g'$. Assumption \eqref{G1} gives
\[
  g'(r)\le \frac{C_*}{c_*}2^{m-1}g'(s) \quad\text{whenever }|r|\le2|s|,
\]
so the scale-comparison condition is satisfied. The term $f'(u)v$ depends on the underlying solution $u$, but the
uniform $\V$ bound ensures that it belongs to $L^2(J\times\Omega)$. We therefore apply the chord estimate and weighted time-difference
argument with this term treated as a source. After verifying the required chain rule for the nonlinear transform, we obtain the differentiated energy balance in distributions.

Combining the differentiated balance with a truncated test yields a distributional identity for the strong energy.
The endpoint energy inequality then gives strong continuity in time and the strong energy equality, including at $t=0$.
This equality also yields continuity of $S(t):\V\to\V$ for each fixed $t\ge0$.
We then apply the energy method of \cite{ball04,mrw98} to a modified strong energy to establish asymptotic compactness in $\V$.
Together with invariance, this shows that the known energy-space attractor is compact and attracting in $\V$.
The main result is stated in Theorem~\ref{thm:strong-attractor}.

The rest of this paper is organized as follows.
Section~\ref{sec:known} introduces the notation and recalls the known results on weak and strong solutions.
Section~\ref{sec:energy} establishes the additional positive-time regularity, the differentiated distributional balance, and the strong energy equality.
Section~\ref{sec:dependence} proves continuous dependence in the strong phase space, and Section~\ref{sec:compact} establishes asymptotic compactness.
Section~\ref{sec:attractor} establishes the existence of the strong global attractor.

\section{Preliminaries}\label{sec:known}
We recall the phase spaces
\[
  \H=H^1_0(\Omega)\times L^2(\Omega),\qquad \V=(H^2(\Omega)\cap H^1_0(\Omega))\times H^1_0(\Omega),
\]
equipped with the norms
\[
  \|(u,v)\|_{\H}=\left(\|\nabla u\|^2+\|v\|^2\right)^{1/2},\qquad \|(u,v)\|_{\V}=\left(\|\Delta u\|^2+\|\nabla v\|^2\right)^{1/2}.
\]
The inner product and norm in $L^2(\Omega)$ are denoted by $\langle\cdot,\cdot\rangle$ and $\|\cdot\|$, respectively, while $\|\cdot\|_q$ denotes the norm in $L^q(\Omega)$.
The duality pairing between $H^{-1}(\Omega)$ and $H^1_0(\Omega)$ is denoted by $\langle\cdot,\cdot\rangle_{H^{-1},H^1_0}$.
For a Hilbert space $X$, $C_w(J;X)$ denotes the space of weakly continuous $X$-valued functions on $J$.
Throughout the paper, $C$ denotes a generic positive constant which may change from line to line.
Subscripts indicate dependence on the specified parameters; the domain, the fixed force and the nonlinearities are suppressed from this notation.

We recall the definitions of weak and strong solutions, followed by the existence results and uniform bounds established in \cite{Liu26}.
In the energy argument, we use only the regularity obtained from the Galerkin approximation, as stated below; strong continuity in time will be proved independently.

\begin{Def}[Weak solution]
  A function $u$ satisfying
  $$u\in C([0,T];H^1_0(\Omega)),~~ u_t\in C([0,T];L^2(\Omega))\cap L^{m+1}([0,T]\times\Omega)$$
  is called a weak solution of problem \eqref{eq:wave-equation} on $[0,T]$ if $u(0)=u_0$, $u_t(0)=u_1$, and the equation holds in the sense of distributions, i.e.,
  $$\int_{0}^{T}\!\int_\Omega \left(-u_t\psi_t+g(u_t)\psi+\nabla u\cdot\nabla \psi+f(u)\psi\right)\td x \td t=\int_{0}^{T}\!\int_\Omega \phi\psi\td x\td t$$
  for any $\psi \in C_0^{\infty}((0,T)\times \Omega)$.
\end{Def}
\begin{Def}[Strong solution]
  A weak solution $u$ of problem \eqref{eq:wave-equation} on $[0,T]$ is called a strong solution if
  \[
    u\in L^\infty(0,T;H^2(\Omega)\cap H^1_0(\Omega)),\qquad
    u_t\in L^\infty(0,T;H^1_0(\Omega)),
  \]
  and
  \begin{itemize}
    \item $u_t\in L^1(a,b;H^1_0(\Omega))$ and $u_{tt}\in L^1(a,b;L^2(\Omega))$ for any $0<a<b<T$;
    \item $-\Delta u+g(u_t)\in L^2(\Omega)$ for almost every $t\in(0,T)$;
    \item equation \eqref{eq:wave-equation} holds almost everywhere in $(0,T)\times\Omega$.
  \end{itemize}
\end{Def}

By \eqref{eq:damping-growth} and \eqref{eq:damping-derivative-growth}, our assumptions imply those required for the following results from \cite{Liu26}.
The derivative comparison in \eqref{G1} will also be used in Section~\ref{sec:energy}.
\begin{thm}[Weak well-posedness {\cite[Theorems 3.3 and 3.6]{Liu26}}]\label{thm:weak-well-posedness}
  Assume that $\phi\in L^2(\Omega)$ and Assumptions {\rm({\bf G})} and {\rm({\bf F})} hold. Then, for every $(u_0,u_1) \in \H$, there exists a unique global weak solution $u(\cdot)$ of problem \eqref{eq:wave-equation} with the energy estimate
  \begin{equation}\label{eq:weak-energy-estimate}
    \| (u(t),u_t(t))\|_{\H}+\int_{0}^{t}\!\int_{\Omega}g(u_{t}(\tau,x))u_{t}(\tau,x)\td x\td\tau\le Q(\| (u_0,u_1)\|_{\H}+\|\phi\|),
  \end{equation}
  holding for any $t\ge 0$, where $Q(\cdot)$ is a continuous increasing function that is independent of $u$. Moreover, the solution depends continuously on the initial data in $C([0,T];\H)$ for every $T>0$.
\end{thm}

By Theorem~\ref{thm:weak-well-posedness}, the solution semigroup $\{S(t)\}_{t\ge0}$ associated with problem \eqref{eq:wave-equation} is well defined on $\H$ by
\begin{equation}\label{eq:semigroup-definition}
  S(t)(u_0,u_1)=(u(t),u_t(t)),\qquad t\ge0.
\end{equation}
This semigroup is continuous on $\H$ and has the following attractor.
\begin{thm}[Energy-space global attractor {\cite[Theorems 4.4 and 5.5]{Liu26}}]\label{thm:energy-attractor}
  Let the assumptions of Theorem~\ref{thm:weak-well-posedness} hold. Then the semigroup $\{S(t)\}_{t\ge0}$ associated with problem \eqref{eq:wave-equation} possesses a global attractor $\mr{A}$ in the phase space $\H$.
  Furthermore, the global attractor $\mr{A}$ is bounded in $\V$.
\end{thm}
\begin{thm}[Global regularity and uniform bounds {\cite[Theorem 3.5 and Lemma 5.1]{Liu26}}]\label{thm:global-regularity}
  Let the assumptions of Theorem~\ref{thm:weak-well-posedness} hold. For initial data $(u_0,u_1)\in\V$, the unique global strong solution satisfies the following regularity properties for every $T>0$:
  \begin{equation}\label{eq:base-regularity}
    \begin{gathered}
      u\in L^\infty(0,T;H^2(\Omega)\cap H^1_0(\Omega)),\\
      v=u_t\in L^\infty(0,T;H^1_0(\Omega)),\qquad
      v_t\in L^2(0,T;L^2(\Omega)).
    \end{gathered}
  \end{equation}
  For every bounded $B\subset\V$, these solutions satisfy
  \[
    \sup_{z\in B}\mathop{\rm ess\,sup}_{t\ge0}\|S(t)z\|_\V
    \le Q\left(\sup_{z\in B}\|z\|_\V\right).
  \]
\end{thm}

\section{Energy equality of strong solutions}\label{sec:energy}
In this section, we prove strong continuity in time and the energy balances using only the bounds \eqref{eq:base-regularity}.
Set $v=u_t$. The equation is
\begin{equation}\label{eq:original}
  v_t-\Delta u+g(v)+f(u)=\phi.
\end{equation}
The starting regularity implies $u\in W^{1,\infty}(0,T;H^1_0(\Omega))$ and $v\in H^1(0,T;L^2(\Omega))$. Thus
\begin{equation}\label{eq:weak-time-continuity}
  (u, v)\in C([0,T];\H)\cap C_w([0,T];\V).
\end{equation}
Indeed, the lower-order continuity and the uniform higher-order bounds identify every weak subsequential limit at any convergent sequence of times. In particular, these representatives take values in $\V$ at every time, including zero, and the uniform bounds extend from almost every time to every time.
Interpolation also gives
\begin{equation}\label{eq:lower-time-continuity}
  u\in C([0,T];H^{2-\eta}(\Omega))\quad(0<\eta<1),
  \qquad u\in C([0,T];L^\infty(\Omega)).
\end{equation}
For the last assertion choose $\eta<1/2$. Hence $f(u)\in C([0,T];H^1_0(\Omega))$ and $\pt f(u)=f'(u)v\in C([0,T];L^2(\Omega))$.
Since $\Delta u,f(u),\phi\in L^\infty(0,T;L^2(\Omega))$ and $v_t\in L^2(0,T;L^2(\Omega))$ by \eqref{eq:base-regularity}, equation~\eqref{eq:original} directly gives
\[
  g(v)=\phi+\Delta u-f(u)-v_t\in L^2(0,T;L^2(\Omega)).
\]
Time integrals and time-space norms below are taken over bounded intervals unless otherwise stated; local assertions for $v_t$ concern compact intervals in $(0,\infty)$.
For a family of solutions with a uniform $\V$-bound, denote this bound by $M$. Then $u$, $f'(u)$ and $f''(u)$ have uniform $L^\infty(\Omega)$ bounds depending on $M$.
Define the actual strong energy at every time by
\begin{equation}\label{eq:strong-energy-definition}
  E_{\V}(u(t))=\frac12\|\nabla v(t)\|^2+\frac12\|\Delta u(t)\|^2+\langle\phi,\Delta u(t)\rangle.
\end{equation}
It is weakly lower semicontinuous in time by \eqref{eq:weak-time-continuity}.
We first establish an energy inequality valid at every endpoint and derive additional regularity at positive times.
We then obtain distributional energy balances and use the endpoint inequality to identify the actual strong energy at every time.
This also proves strong continuity in time.

\subsection{The energy inequality and additional regularity}

\begin{prop}[Strong energy inequality]\label{prop:strong-energy-inequality}
  Let $u$ be a strong solution of \eqref{eq:wave-equation}, with the representatives in \eqref{eq:weak-time-continuity}. Then, for every $0\le s\le t$,
  \begin{equation}\label{eq:strong-energy-inequality}
    E_{\V}(u(t))+\int_s^t\!\int_\Omega g'(v)|\nabla v|^2\td x\td\tau
    \le E_{\V}(u(s))-\int_s^t\!\int_\Omega f'(u)\nabla u\cdot\nabla v\td x\td\tau.
  \end{equation}
  In particular, on a family of these solutions with a uniform $\V$ bound $M$,
  \begin{equation}\label{eq:spatial-dissipation}
    \int_s^t\!\int_\Omega g'(v)|\nabla v|^2\td x\td\tau
    \le C_M(1+t-s),
  \end{equation}
  where $C_M$ is independent of $s$ and $t$.
\end{prop}
\begin{proof}
  Fix $0\le s<t<\infty$ and choose $T>t$. Since $-\Delta v$ is not initially known to belong to $L^2(\Omega)$, we first regularize the proposed test function. For $\varepsilon>0$, let $R_\varepsilon=(I-\varepsilon\Delta)^{-1}$ be the Dirichlet resolvent.
  Since $-\Delta R_\varepsilon$ is bounded on $L^2(\Omega)$, the function $-\Delta R_\varepsilon v$ belongs to $C([s,t];L^2(\Omega))$.
  By \eqref{eq:base-regularity} and \eqref{eq:original}, both $v_t$ and $g(v)$ belong to $L^2(s,t;L^2(\Omega))$, including when $s=0$.
  All pairings of the terms in \eqref{eq:original} with $-\Delta R_\varepsilon v$ are therefore integrable in time on $[s,t]$. Introduce the regularized energy
  \[
    E_{\V,\varepsilon}(u)=\frac12\langle v,-\Delta R_\varepsilon v\rangle
    +\frac12\langle \Delta u,R_\varepsilon\Delta u\rangle
    +\langle \phi,\Delta R_\varepsilon u\rangle.
  \]
  For fixed $\varepsilon$, the second term extends to a continuous quadratic form on $H^1_0(\Omega)$: in Dirichlet spectral coordinates its multiplier satisfies $\lambda^2/(1+\varepsilon\lambda)\le\lambda/\varepsilon$.
  Since $u\in W^{1,\infty}(s,t;H^1_0(\Omega))$, the derivative of this quadratic form along $u$ is $\langle\Delta u,\Delta R_\varepsilon v\rangle$ almost everywhere.
  The kinetic term is absolutely continuous because $v\in H^1(s,t;L^2(\Omega))$ and $-\Delta R_\varepsilon$ is bounded on $L^2(\Omega)$. The force term is also absolutely continuous in time.
  The lower-order time continuity in \eqref{eq:weak-time-continuity} identifies the endpoint values with the regularized energy evaluated at the chosen representatives.
  These properties justify multiplying \eqref{eq:original} by $-\Delta R_\varepsilon v$ and integrating over $[s,t]\times\Omega$. We obtain
  \[
    E_{\V,\varepsilon}(u(t))-E_{\V,\varepsilon}(u(s))
    +\int_s^t\langle g(v),-\Delta R_\varepsilon v\rangle\td\tau
    =-\int_s^t\langle f(u),-\Delta R_\varepsilon v\rangle\td\tau.
  \]
  To estimate the damping term, for $k\ge c_*$ define $g_k(0)=0$ and $g_k'(s)=\min\{g'(s),k\}$. The function $g_k$ is Lipschitz, and the Sobolev chain rule gives $g_k(v)\in L^\infty(s,t;H^1_0(\Omega))$.
  The difference $g-g_k$ is increasing and vanishes at zero. Set $w=R_\varepsilon v$. Then $w\in H^2(\Omega)\cap H^1_0(\Omega)$ solves
  \begin{equation}\label{eq:resolvent}
    w-\varepsilon\Delta w=v \quad\text{in }\Omega,
    \qquad w=0 \quad\text{on }\partial\Omega.
  \end{equation}
  Since $w\in H^2(\Omega)\cap H^1_0(\Omega)\hookrightarrow L^\infty(\Omega)$, we have $g(w)-g_k(w)\in H^1_0(\Omega)$, so this function can be used as a test function in \eqref{eq:resolvent}.
  The monotonicity of $g-g_k$ and integration by parts in the resolvent equation now give
  \[
    \langle g(v)-g_k(v),v-w\rangle \ge\langle g(w)-g_k(w),v-w\rangle=\varepsilon\int_\Omega(g'(w)-g_k'(w))|\nabla w|^2\td x\ge0.
  \]
  Consequently,
  \[
    \langle g(v),-\Delta R_\varepsilon v\rangle\ge\langle g_k(v),-\Delta R_\varepsilon v\rangle
    =\langle \nabla g_k(v),\nabla R_\varepsilon v\rangle.
  \]
  For fixed $k$, the right side converges to $\int_\Omega g_k'(v)|\nabla v|^2\td x$ in $L^1(s,t)$, since $ \nabla g_k(v)=g'_k(v)\nabla v\in L^\infty(s,t;L^2(\Omega))$ and $R_\varepsilon v\to v$ in $L^2(s,t;H^1_0(\Omega))$.
  The regularized energies at $s$ and $t$ converge to $E_{\V}(u(s))$ and $E_{\V}(u(t))$, respectively. For the source term, $f(0)=0$ and the boundedness of $f'(u)$ ensure that $f(u)\in C([s,t];H^1_0(\Omega))$. Hence
  \[
    \langle f(u),-\Delta R_\varepsilon v\rangle=\langle f'(u)\nabla u,\nabla R_\varepsilon v\rangle
    \longrightarrow\langle f'(u)\nabla u,\nabla v\rangle
  \]
  in $L^1(s,t)$. Passing to the limit as $\varepsilon\downarrow0$ yields \eqref{eq:strong-energy-inequality} with $g_k'$ in place of $g'$.

  Letting $k\to\infty$ and applying monotone convergence to $\int_s^t\!\int_\Omega g_k'(v)|\nabla v|^2\td x\td\tau$ proves \eqref{eq:strong-energy-inequality} directly for all $0\le s<t$.
  Finally, the uniform $\V$ bound and $|f'(u)|\le C_M$ control the energies at $s,t$ and the nonlinearity term. The claimed dissipation estimate follows from \eqref{eq:strong-energy-inequality}.
\end{proof}

\begin{prop}[Additional regularity at positive times]\label{prop:positive-time-regularity}
  Let $J\Subset(0,\infty)$ be a compact interval. Then
  \begin{equation}\label{eq:positive-time-regularity}
    v_t,g(v)\in L^\infty(J;L^2(\Omega)),\qquad
    \int_J\!\int_\Omega g'(v)|v_t|^2\td x\td t<\infty.
  \end{equation}
  The constants depend only on the uniform $\V$ bound, the length of $J$, and the chosen left margin. In particular, the estimates are uniform under time translation when these quantities are fixed.
\end{prop}
\begin{proof}
  Set $G(r)\triangleq\int_0^r g(s)\td s$. Testing $v_t+g(v)=\phi+\Delta u-f(u)$ with $g_k(v)$, using $g(v)g_k(v)\ge|g_k(v)|^2$ and the time chain rule for $\int_\Omega\int_0^v g_k(r)\td r\td x$, and then letting $k\to\infty$, gives, for $0<a<b$,
  \[
    \int_a^b\|g(v)\|^2\td\tau \le2\int_\Omega G(v(a))\td x +\int_a^b\|\phi+\Delta u-f(u)\|^2\td\tau
    \le C_M(1+b-a).
  \]
  Here $0\le G(r)\le C(|r|^2+|r|^{m+1})$ and $m+1\le6$. Equation~\eqref{eq:original} gives the same bound for $\int_c^d\|v_t\|^2\td\tau$.

  Let $J=[a,b]$ and choose $\varepsilon>0$ such that $a-\varepsilon>0$. For $0<h<\varepsilon/2$, define
  \[
    D^{+}_h u(t)=\frac{u(t+h)-u(t)}h.
  \]
  Write $J_\varepsilon=(a-\varepsilon,b+\varepsilon)$. For fixed $h$, \eqref{eq:base-regularity} and the lower-order continuity give
  \begin{equation}\label{eq:time-difference-regularity}
    \begin{aligned}
      D^{+}_h u     & \in L^\infty(J_\varepsilon;H^2(\Omega)\cap H^1_0(\Omega))\cap W^{1,\infty}(J_\varepsilon;H^1_0(\Omega)), \\
      \pt D^{+}_h u & \in L^\infty(J_\varepsilon;H^1_0(\Omega))\cap H^1(J_\varepsilon;L^2(\Omega)).
    \end{aligned}
  \end{equation}
  In particular $\nabla D^{+}_h u$ and $\pt D^{+}_h u$ are strongly continuous in $L^2$ for this fixed $h$. Taking the time difference of \eqref{eq:original} therefore gives an $L^2(\Omega)$ identity,
  \begin{equation}\label{eq:time-difference-equation}
    \ptt D^{+}_h u-\Delta D^{+}_h u+g_h\pt D^{+}_h u+f_hD^{+}_h u=0,
  \end{equation}
  where
  \[
    g_h(t,x)=\int_0^1g'(v(t)+\theta(v(t+h)-v(t)))\td\theta, \quad
    f_h(t,x)=\int_0^1f'(u(t)+\theta(u(t+h)-u(t)))\td\theta.
  \]
  Then $|f_h|\le C_M$ and $g_h\pt D^{+}_h u=[g(v(t+h))-g(v(t))]/h\in L^2(a-\varepsilon,b;L^2(\Omega))$.

  By the regularity \eqref{eq:time-difference-regularity}, $\pt D^{+}_h u$ is an admissible test function. Multiplying the difference equation \eqref{eq:time-difference-equation} by $\pt D^{+}_h u$ and integrating over $\Omega$, we obtain
  \begin{equation}\label{eq:time-difference-energy}
    \frac{\td E_h}{\td t}+\int_\Omega g_h|\pt D^{+}_h u|^2\td x=-\langle f_hD^{+}_h u,\pt D^{+}_h u\rangle,\qquad
    E_h=\frac12\|\pt D^{+}_h u\|^2+\frac12\|\nabla D^{+}_h u\|^2.
  \end{equation}
  Since $g_h\ge c_*$, Young's inequality implies
  \begin{equation}\label{eq:time-difference-energy-estimate}
    \frac{\td E_h}{\td t}+\frac12\int_\Omega g_h|\pt D^{+}_h u|^2\td x\le C\|f_h D^{+}_h u\|^2\le  C_M.
  \end{equation}
  Jensen's inequality gives
  \[
    \int_{a-\varepsilon}^{a-\varepsilon/2}\!\|\pt D^{+}_h u(s)\|^2\td s \le\int_{a-\varepsilon}^{a}\!\|v_t(s)\|^2\td s.
  \]
  The preceding uniform bound controls the right-hand side independently of $h$ and of the position of $J$.
  Moreover $\|\nabla D^{+}_h u(s)\|\le M$. Thus there is $\tau_h\in[a-\varepsilon,a-\varepsilon/2]$ with
  $E_h(\tau_h)\le C_{M,\varepsilon}$. Integrating \eqref{eq:time-difference-energy-estimate} from $\tau_h$ bounds
  $\sup_J E_h$ and $\int_J\!\int_\Omega g_h|\pt D^{+}_h u|^2\td x\td t$ independently of $h$.
  Since $\pt D^{+}_h u=\int_0^1v_t(t+\theta h)\td\theta$, translation continuity gives
  $\pt D^{+}_h u\to v_t$ in $L^2(J;L^2(\Omega))$. Along a subsequence both this convergence and
  $v(t+h)\to v(t)$ hold almost everywhere; continuity of $g'$ then gives $g_h\to g'(v)$.
  The uniform $L^\infty(J;L^2(\Omega))$ estimate and Fatou's lemma now yield the bounds on $v_t$ and the weighted integral in \eqref{eq:positive-time-regularity}.
  Finally \eqref{eq:original} supplies the $L^\infty(J;L^2(\Omega))$ bound on $g(v)$.
  The constants depend only on $M$, the length of $J$, and its chosen left margin $\varepsilon$, so they are uniform under time translation.
\end{proof}

Before differentiating \eqref{eq:original}, we verify the chain rule for its nonlinear terms.
Fix a compact interval $J\Subset(0,\infty)$.
By \eqref{eq:damping-derivative-growth}, $g'(s)\le C(1+|s|^4)$ and $v\in L^\infty(J;L^6(\Omega))$ give $\sqrt{g'(v)}\in L^\infty(J;L^3(\Omega))$.
Together with the weighted temporal dissipation in \eqref{eq:positive-time-regularity}, H\"older's inequality yields
\[
  \|g'(v)v_t\|_{L^2(J;L^{6/5}(\Omega))}
  \le\|\sqrt{g'(v)}\|_{L^\infty(J;L^3(\Omega))}
  \|\sqrt{g'(v)}v_t\|_{L^2(J;L^2(\Omega))}<\infty.
\]
The Lipschitz chain rule gives $\pt g_k(v)=g_k'(v)v_t$, while $|g_k(v)|\le|g(v)|$ gives $g_k(v)\to g(v)$ in $L^2(J;L^2(\Omega))$.
Since $g_k'(v)v_t\to g'(v)v_t$ almost everywhere and $|g_k'(v)v_t|\le g'(v)|v_t|\in L^2(J;L^{6/5}(\Omega))$, dominated convergence in this mixed norm gives
$\pt g(v)=g'(v)v_t$ in distributions.
The boundedness of $u$ and $f'(u)$ also gives $\pt f(u)=f'(u)v$. We may consequently differentiate \eqref{eq:original} in the sense of distributions and obtain
\begin{equation}\label{eq:differentiated-equation}
  v_{tt}-\Delta v+g'(v)v_t+f'(u)v=0.
\end{equation}
Since $H^1_0(\Omega)\hookrightarrow L^6(\Omega)$, we have $L^{6/5}(\Omega)\hookrightarrow H^{-1}(\Omega)$. Equation~\eqref{eq:differentiated-equation} therefore gives
\begin{equation}\label{eq:differentiated-equation-regularity}
  g'(v)v_t\in L^2(J;L^{6/5}(\Omega)),\qquad
  v_{tt}\in L^2(J;H^{-1}(\Omega)).
\end{equation}
Together with $v_t\in L^\infty(J;L^2(\Omega))$, the last bound gives a weakly continuous $L^2(\Omega)$ representative of $v_t$.
The $L^\infty(J;L^2)$ bound on $g(v)$ extends to every interior time by Fatou's lemma and the continuity of $v$ in $L^2$.
For any sequence $t_n\to t$ of interior times, convergence in measure and this uniform bound identify every weak $L^2$ limit of $g(v(t_n))$ as $g(v(t))$.
Thus $g(v)\in C_w(J;L^2(\Omega))$.
Since $\phi+\Delta u-f(u)$ is weakly continuous in $L^2$ by \eqref{eq:weak-time-continuity} and \eqref{eq:lower-time-continuity}, equation \eqref{eq:original} holds at every positive time for these representatives.

\subsection{A distributional energy balance for the time-differentiated equation}
We use the chord and weighted time-difference estimates of \cite[Lemmas 3.8 and 3.9]{Liu_displacement} to prove a distributional balance for \eqref{eq:differentiated-equation}.
For this purpose, define
\[
  P(s)=\int_0^s\sqrt{g'(r)}\td r,\qquad s\in\R.
\]
By condition \eqref{G1}, $g'$ satisfies the scale-comparison condition
\begin{equation}\label{eq:damping-scale-comparison}
  g'(r)\le \frac{C_*}{c_*}2^{m-1} g'(s)\quad\text{for }|r|\le2|s|.
\end{equation}
The chord estimate in \cite[Lemma 3.8]{Liu_displacement} gives
\begin{equation}\label{eq:endpoint-chord}
  g'(r)|r-s|^2\le16C|P(r)-P(s)|^2 \qquad(r,s\in\mathbb R).
\end{equation}

Using this estimate, for the centered time difference
\[
  D_hv=\frac{v(t+h)-v(t-h)}{2h},
\]
we have
\begin{equation}\label{eq:weighted-time-difference-convergence}
  \sqrt{g'(v)}\,D_hv\longrightarrow\sqrt{g'(v)}v_t  \quad\text{strongly in }L^2(J\times\Omega) \quad \text{as} \quad h\searrow 0.
\end{equation}

\begin{thm}[Distributional energy balance for the time-differentiated equation]
  \label{thm:differentiated-energy-balance}
  Under the hypotheses of Theorem~\ref{thm:global-regularity}, the velocity $v=u_t$ satisfies
  \begin{equation}\label{eq:differentiated-energy-balance}
    \frac{\td}{\td t}\left(\frac12\|v_t\|^2+\frac12\|\nabla v\|^2\right)+\int_\Omega\big[g'(v)|v_t|^2+f'(u)vv_t\big]\td x=0
    \quad\text{in }\mathscr D'(0,\infty).
  \end{equation}
\end{thm}
\begin{proof}
  Let $J\Subset(0,\infty)$ be a compact interval. Proposition~\ref{prop:positive-time-regularity} and \eqref{eq:differentiated-equation-regularity} give
  \[
    \begin{gathered}
      v\in L^\infty(J;H^1_0(\Omega))\cap H^1(J;L^2(\Omega)),\quad v_t\in L^\infty(J;L^2(\Omega)),\\
      g'(v)v_t\in L^2(J;L^{6/5}(\Omega)),\qquad v_{tt}\in L^2(J;H^{-1}(\Omega)).
    \end{gathered}
  \]
  For $\psi\in C_c^\infty(\operatorname{int}J)$ and sufficiently small $h>0$, we have
  \[\psi D_hv\in L^2(J;H^1_0(\Omega)) \quad \text{and}\quad \pt (\psi D_hv)=\psi'D_hv+\psi D_hv_t\in L^2(J;L^2(\Omega)).\]
  Thus $\psi D_hv$ is an admissible test function for \eqref{eq:differentiated-equation}. The acceleration term is understood as
  \[
    \int_J\big\langle v_{tt},\psi D_hv\big\rangle_{H^{-1},H^1_0}\td t.
  \]
  Testing the equation and integrating this term by parts in time, we obtain
  \begin{equation}\label{eq:differentiated-energy-test}
    \begin{aligned}
      0= & -\int_J\psi'\langle v_t,D_hv\rangle\td t-\int_J\psi\langle v_t,D_hv_t\rangle\td t +\int_J\psi\langle \nabla v,D_h\nabla v\rangle\td t \\
         & +\int_J\!\int_\Omega\psi\,g'(v)v_tD_hv\td x\td t+\int_J\psi\langle f'(u)v,D_hv\rangle\td t.
    \end{aligned}
  \end{equation}
  The support of $\psi$ and its small translates is contained in the interior of $J$, so no endpoint terms occur.

  Let $X$ be a Hilbert space and $w\in L^2(J;X)$. Extend $w$ and $\psi$ by zero outside $J$. A change of variables gives
  \begin{align*}
    \int_J\psi(t)\langle w(t),D_hw(t)\rangle_X\td t
     & =\int_{\mathbb R}\frac{\psi(t)-\psi(t+h)}{2h}\langle w(t),w(t+h)\rangle_X\td t \\
     & \longrightarrow-\frac12\int_J\psi'(t)\|w(t)\|_X^2\td t.
  \end{align*}
  Apply this identity first with $X=L^2(\Omega)$ and $w=v_t$, and then with $X=L^2(\Omega)^3$ and $w=\nabla v$.
  Together with the $L^2$ convergence $D_hv\to v_t$ on the support of $\psi$, this shows that the first three terms in \eqref{eq:differentiated-energy-test} converge to $-\int_J\psi'\left(\frac12\|v_t\|^2+\frac12\|\nabla v\|^2\right)\td t$.

  For the damping term, weighted convergence \eqref{eq:weighted-time-difference-convergence} implies that
  \begin{align*}
    \int_J\!\int_\Omega\psi\,g'(v)v_tD_hv\td x\td t
     & =\int_J\!\int_\Omega\psi[\sqrt{g'(v)}v_t][\sqrt{g'(v)}D_hv]\td x\td t \\
     & \longrightarrow\int_J\!\int_\Omega\psi g'(v)|v_t|^2\td x\td t.
  \end{align*}
  Since $u$ is bounded in $L^\infty(J\times\Omega)$, $f'(u)v\in L^2(J\times\Omega)$. The unweighted convergence of $D_hv$
  therefore gives convergence of the last term to $\int_J\psi\langle f'(u)v,v_t\rangle\td t$. It follows that
  \[
    -\int_J\psi'\left(\frac12\|v_t\|^2+\frac12\|\nabla v\|^2\right)\td t+\int_J\!\int_\Omega\psi g'(v)|v_t|^2\td x\td t+\int_J\psi\langle f'(u)v,v_t\rangle\td t=0.
  \]
  Since $J$ is arbitrary, this proves \eqref{eq:differentiated-energy-balance}.
\end{proof}
\subsection{The strong energy equality}

\begin{thm}[Strong continuity in time and strong energy equality]\label{thm:strong-energy-equality}
  Under the hypotheses of Theorem~\ref{thm:global-regularity}, the strong solution $u$ satisfies
  \begin{equation}\label{eq:trajectory-continuity}
    (u,u_t)\in C([0,\infty);\V).
  \end{equation}
  Moreover, for all $0\le s\le t$,
  \begin{equation}\label{eq:strong-energy-equality}
    E_{\V}(u(t))-E_{\V}(u(s))+\int_s^t\!\int_\Omega
    \big[g'(v)|\nabla v|^2+f'(u)\nabla u\cdot\nabla v\big]\td x\td\tau=0.
  \end{equation}
\end{thm}
\begin{proof}
  We derive a distributional identity for $E_\V$ and then identify its values at every time using Proposition~\ref{prop:strong-energy-inequality}.

    {\it (i) Decomposition of the strong energy.}
  Since $\Delta u+\phi=v_t+g(v)+f(u)$ by \eqref{eq:original}, we have almost everywhere
  \begin{equation}\label{eq:strong-energy-decomposition}
    \begin{aligned}
      E_{\V}(u)
       & =\frac12\|\nabla v\|^2+\frac12\|\Delta u+\phi\|^2-\frac12\|\phi\|^2 \\
       & =\frac12\|\nabla v\|^2+\frac12\|v_t+g(v)+f(u)\|^2-\frac12\|\phi\|^2 \\
       & =\frac12\|v_t\|^2+\frac12\|\nabla v\|^2+L-\frac12\|\phi\|^2,
    \end{aligned}
  \end{equation}
  where
  \[
    L=\langle v_t,g(v)\rangle+\frac12\|g(v)\|^2+\langle v_t+g(v),f(u)\rangle+\frac12\|f(u)\|^2.
  \]

  {\it (ii) A combined truncated balance for $L$.}
  Fix a compact interval $J\Subset(0,\infty)$. Use the Lipschitz truncations $g_k$ from Proposition~\ref{prop:strong-energy-inequality} and define
  \[
    \widetilde{G}_k(s)=\int_0^s g'(r)g_k(r)\td r.
  \]
  Since $|g_k(s)|\le|g(s)|$ and $g_k(s)$ has the same sign as $s$,
  \[
    0\le \widetilde{G}_k(s)\le\frac12g(s)^2,\qquad
    \widetilde{G}_k(s)\longrightarrow\frac12g(s)^2,\qquad
    \widetilde{G}_k(s)\le k|s||g(s)|\le C_k(1+|s|^{m+1}).
  \]
  The Sobolev chain rule and \eqref{eq:lower-time-continuity} give
  \[
    g_k(v)+f(u)\in L^2(J;H^1_0(\Omega))\cap H^1(J;L^2(\Omega)),
  \]
  with time derivative $g_k'(v)v_t+f'(u)v$ and spatial gradient $g_k'(v)\nabla v+f'(u)\nabla u$.
  Thus $g_k(v)+f(u)$ is an admissible test function in \eqref{eq:differentiated-equation}. For $\psi\in C_c^\infty(J)$, the acceleration term is understood as
  \[
    \int_J\big\langle v_{tt},\psi[g_k(v)+f(u)]\big\rangle_{H^{-1},H^1_0}\td t.
  \]
  Testing \eqref{eq:differentiated-equation} with $\psi[g_k(v)+f(u)]$, integrating by parts in time, and using $\pt g(v)=g'(v)v_t$ and $\pt f(u)=f'(u)v$, we obtain the distributional identity
  \begin{equation}\label{eq:truncated-combined-balance}
    \begin{aligned}
        & \frac{\td}{\td t}\left( \langle v_t,g_k(v)+f(u)\rangle+\int_\Omega \widetilde{G}_k(v)\td x
      +\langle g(v),f(u)\rangle+\frac12\|f(u)\|^2\right)                                                                                                            \\
      = & \int_\Omega g_k'(v)(|v_t|^2-|\nabla v|^2)\td x -\int_\Omega f'(u)\nabla u\cdot\nabla v\td x+\langle v_t,f'(u)v\rangle +\langle g(v)-g_k(v),f'(u)v\rangle.
    \end{aligned}
  \end{equation}
  The last term tends to zero in $L^1(J)$ since $g_k(v)\to g(v)$ in $L^2(J;L^2(\Omega))$ and $f'(u)v\in L^2(J;L^2(\Omega))$.
  The weighted terms converge in $L^1(J)$ by dominated convergence and the spatial and temporal dissipation bounds.
  The quantity in parentheses on the left converges to $L$ in $L^1(J)$ by the bounds on $\widetilde{G}_k$ and $g_k$, together with $v_t,g(v)\in L^\infty(J;L^2(\Omega))$.
  Hence
  \begin{equation}\label{eq:combined-energy-balance}
    \frac{\td}{\td t}L=\int_\Omega g'(v)(|v_t|^2-|\nabla v|^2)\td x-\int_\Omega f'(u)\nabla u\cdot\nabla v\td x
    +\langle v_t,f'(u)v\rangle
  \end{equation}
  in $\mathscr D'(J)$. In particular, $L$ has an absolutely continuous representative on $J$.

    {\it (iii) The distributional strong energy identity.}
  Adding \eqref{eq:differentiated-energy-balance} and \eqref{eq:combined-energy-balance} cancels the weighted acceleration and source terms.
  By \eqref{eq:strong-energy-decomposition}, and since $J$ is arbitrary, this gives
  \begin{equation}\label{eq:strong-energy-distributional-balance}
    \frac{\td}{\td t}E_{\V}(u)=-\int_\Omega g'(v)|\nabla v|^2\td x-\int_\Omega f'(u)\nabla u\cdot\nabla v\td x\quad\text{in }\mathscr D'(0,\infty).
  \end{equation}
  For every finite $T>0$, Proposition~\ref{prop:strong-energy-inequality} gives $\int_\Omega g'(v)|\nabla v|^2\td x\in L^1(0,T)$, while the uniform $\V$ bound gives $\left|\int_\Omega f'(u)\nabla u\cdot\nabla v\td x\right|\le C_M$.
  Hence $E_{\V}(u)$ has a representative $\widetilde E$ that is absolutely continuous on $[0,T]$ for every $T>0$, satisfies \eqref{eq:strong-energy-distributional-balance}, and equals the actual energy almost everywhere.

    {\it (iv) Identification of the energy at every endpoint.}
  Fix $t_0\ge0$ and choose a sequence of times $t_n\downarrow t_0$ such that $E_{\V}(u(t_n))=\widetilde E(t_n)$.
  Weak continuity in \eqref{eq:weak-time-continuity}, together with continuity of $\langle\phi,\Delta u\rangle$, gives
  \[
    E_{\V}(u(t_0))\le
    \liminf_{n\to \infty}E_{\V}(u(t_n))
    =\widetilde E(t_0).
  \]
  Conversely, the strong energy inequality \eqref{eq:strong-energy-inequality} gives
  \[
    E_{\V}(u(t_n))\le E_{\V}(u(t_0))+C_M(t_n-t_0).
  \]
  Letting $n\to \infty$ yields $\widetilde E(t_0)\le E_{\V}(u(t_0))$.
  Therefore the actual energy equals $\widetilde E$ at every time, including $t=0$.
  Integrating \eqref{eq:strong-energy-distributional-balance} over $[s,t]$ for arbitrary $0\le s\le t$ proves \eqref{eq:strong-energy-equality}.

  {\it (v) Strong continuity in time.}
  Both the actual strong energy and the force pairing are continuous. Thus
  \[
    \|\Delta u(t)\|^2+\|\nabla v(t)\|^2
    =2E_{\V}(u(t))-2\langle\phi,\Delta u(t)\rangle
  \]
  is continuous. For any $t_n\to t$, \eqref{eq:weak-time-continuity} gives weak convergence of $(u(t_n),v(t_n))$ to $(u(t),v(t))$ in $\V$, and the displayed identity gives convergence of their norms.
  Weak convergence and convergence of norms in the Hilbert space $\V$ imply strong convergence, proving \eqref{eq:trajectory-continuity}.
\end{proof}

\section{Continuous dependence in the strong phase space}\label{sec:dependence}
We now prove continuous dependence on the initial data in $\V$ for each fixed time.
\begin{lemma}[Continuity in $\V$]\label{lem:strong-continuity}
  For every fixed $t\ge0$, the solution map $S(t):\V\to\V$ is continuous.
\end{lemma}
\begin{proof}
  The assertion is immediate for $t=0$. Fix $t>0$, choose $T>t$, and let $z_n\to z$ in $\V$. Write $(u_n,v_n)=S(\cdot)z_n$ and
  $(u,v)=S(\cdot)z$. The uniform strong bounds and continuous dependence in $\H$ imply
  $(u_n,v_n)\to(u,v)$ in $C([0,T];\H)$ and weak convergence in the strong phase space at every fixed time.
  Interpolation gives $u_n\to u$ in $C([0,T];H^{2-\eta}(\Omega))$ for $0<\eta<1/2$, hence in $C([0,T];L^\infty(\Omega))$ and $C([0,T];H^1(\Omega))$.
  Thus $f'(u_n)\nabla u_n\to f'(u)\nabla u$ in $L^2((0,T)\times\Omega)^3$, whereas $\nabla v_n\rightharpoonup\nabla v$ in $L^2((0,T)\times\Omega)^3$.

  We first verify lower semicontinuity of the spatial dissipation. With the truncations $g_k$ from Proposition~\ref{prop:strong-energy-inequality}, define
  \[
    P_k(s)=\int_0^s\sqrt{g_k'(r)}\td r,\qquad
    P(s)=\int_0^s\sqrt{g'(r)}\td r.
  \]
  Since $P_k$ is Lipschitz and $P_k(0)=0$, the spatial chain rule gives
  \[
    P_k(v_n)\in L^2(0,T;H^1_0(\Omega)),\qquad
    \nabla P_k(v_n)=\sqrt{g_k'(v_n)}\nabla v_n.
  \]
  The bound $|P_k(v_n)|\le C(|v_n|+|v_n|^3)$ and Proposition~\ref{prop:strong-energy-inequality} allow passage to the limit as $k\to\infty$.
  Thus $P(v_n)$ is uniformly bounded in $L^2(0,T;H^1_0(\Omega))$, with $\nabla P(v_n)=\sqrt{g'(v_n)}\nabla v_n$.
  Choose a subsequence $\{n_j\}$ such that
  \[
    \lim_{j\to\infty}\int_0^t\!\int_\Omega g'(v_{n_j})|\nabla v_{n_j}|^2\td x\td\tau
    =\liminf_{n\to\infty}\int_0^t\!\int_\Omega g'(v_n)|\nabla v_n|^2\td x\td\tau.
  \]
  Since $v_{n_j}\to v$ in $L^2((0,T)\times\Omega)$, a further subsequence converges almost everywhere in $(0,T)\times\Omega$. Along this further subsequence, continuity of $P$ gives $P(v_{n_j})\to P(v)$ almost everywhere, and the uniform bound in $L^2(0,T;H^1_0(\Omega))$ identifies its weak limit as $P(v)$. The dissipation integrals still converge to the lower limit of the original sequence, so weak lower semicontinuity gives
  \[
    \int_0^t\!\int_\Omega g'(v)|\nabla v|^2\td x\td\tau
    \le\liminf_n\int_0^t\!\int_\Omega g'(v_n)|\nabla v_n|^2\td x\td\tau.
  \]
  The strong convergence of $f'(u_n)\nabla u_n$ and the weak convergence of $\nabla v_n$ also imply
  \[
    \int_0^t\!\int_\Omega f'(u_n)\nabla u_n\cdot\nabla v_n\td x\td\tau
    \longrightarrow
    \int_0^t\!\int_\Omega f'(u)\nabla u\cdot\nabla v\td x\td\tau.
  \]
  Since $z_n\to z$ in $\V$, the initial strong energies converge. Taking an upper limit in \eqref{eq:strong-energy-equality}, using the preceding limits, and applying the same equality to $u$, we obtain
  \[
    \limsup_n E_\V(u_n(t))\le E_\V(u(t)).
  \]
  Weak convergence in $\V$ at this fixed time gives
  $\langle\phi,\Delta u_n(t)\rangle\to\langle\phi,\Delta u(t)\rangle$.
  Subtracting the force pairing from the energy upper bound yields
  \[
    \limsup_n\bigl(\|\Delta u_n(t)\|^2+\|\nabla v_n(t)\|^2\bigr)
    \le\|\Delta u(t)\|^2+\|\nabla v(t)\|^2.
  \]
  Weak lower semicontinuity gives the reverse lower bound, so the $\V$ norms converge. Together with weak convergence in $\V$, this proves $S(t)z_n\to S(t)z$ strongly in $\V$.
\end{proof}

\section{Asymptotic compactness}\label{sec:compact}
We now prove asymptotic compactness using the strong energy equality and the energy method of \cite{ball04,mrw98}.
Adding a mixed displacement--velocity term to the strong energy yields a balance with positive terms controlling both components of the $\V$ norm.

\begin{lemma}[Asymptotic compactness]\label{lem:asymptotic-compactness}
  Let the assumptions of Theorem~\ref{thm:weak-well-posedness} hold. For every bounded sequence $\{z_n\}\subset\V$ and every sequence $t_n\to\infty$, the sequence $S(t_n)z_n$ has a strongly convergent subsequence in $\V$.
\end{lemma}
\begin{proof}
  {\it (i) Translated trajectories and their limit.}
  Let $M=\sup_n\|z_n\|_\V$, and write
  \[
    (u_n(t),v_n(t))=S(t+t_n)z_n,\qquad
    v_n=\pt u_n,\qquad t\ge-t_n.
  \]
  Theorem~\ref{thm:global-regularity} gives a uniform $\V$ bound depending only on $M$, while Proposition~\ref{prop:positive-time-regularity} bounds $\pt v_n$ in $L^\infty(J;L^2(\Omega))$ on each compact interval $J\subset\R$ for all sufficiently large $n$.
  The compact embedding $\V\hookrightarrow\H$ and a diagonal Arzel\`a--Ascoli argument therefore yield a subsequence such that
  \begin{equation}\label{eq:compact-weak-limit}
    (u_n,v_n)\to(u,v)\quad\text{in }C_{\rm loc}(\R;\H),\qquad
    (u_n(t),v_n(t))\rightharpoonup(u(t),v(t))\quad\text{in }\V.
  \end{equation}
  The weak convergence in $\V$ holds at every fixed time. Moreover, $v=\pt u$ and, after a further extraction, $v_n\to v$ almost everywhere in $\R\times\Omega$.
  By Theorem~\ref{thm:energy-attractor}, $\mr A$ attracts $\{z_n\}$ in $\H$.
  Since $t+t_n\to\infty$ for each fixed $t$, the closedness of $\mr A$ and \eqref{eq:compact-weak-limit} give $(u(t),v(t))\in\mr A$.
  Passing to the limit in the semigroup identity using continuity on $\H$, we also obtain
  \[
    (u(t),v(t))=S(t-s)(u(s),v(s)),\qquad s<t.
  \]
  Thus $(u,v)$ is a complete trajectory in $\mr A$, uniformly bounded in $\V$, and Theorems~\ref{thm:global-regularity} and \ref{thm:strong-energy-equality} give its strong-solution regularity on every bounded time interval.
  Interpolation yields, on every compact interval $J\subset\R$,
  \begin{equation}\label{eq:compact-interpolation}
    u_n\to u\quad\text{in }C(J;H^{2-\eta}(\Omega))\quad(0<\eta<\frac12).
  \end{equation}
  In particular, $u_n\to u$ in $C(J;L^\infty(\Omega))$ and $\nabla u_n\to\nabla u$ in $C(J;L^2(\Omega))$.

    {\it (ii) A modified strong energy.}
  Choose $\alpha_0<\min\{1,c_*/3\}$ and fix $0<\alpha<\alpha_0$. Set
  \[
    E_\alpha(u)=E_\V(u)+\alpha\langle\nabla u,\nabla v\rangle.
  \]
  Uniform boundedness in $\V$ gives $|E_\alpha(u_n(t))|+|E_\alpha(u(t))|\le C_M$ wherever the trajectories are defined, with $C_M$ independent of $\alpha\in(0,\alpha_0)$.

  Combining \eqref{eq:strong-energy-equality} with the equation \eqref{eq:wave-equation} tested by $-\alpha\Delta u$ gives
  \begin{equation}\label{eq:modified-energy-balance}
    \begin{aligned}
          & \frac{\td E_\alpha(u)}{\td t}+\alpha E_\alpha(u)
      +\int_\Omega\left(g'(v)-\frac{3\alpha}{2}\right)|\nabla v|^2\td x
      +\frac\alpha2\|\Delta u\|^2                            \\
      ={} & -\int_\Omega f'(u)\nabla u\cdot\nabla v\td x
      -\alpha\int_\Omega f'(u)|\nabla u|^2\td x+\alpha^2\langle\nabla u,\nabla v\rangle
      -\alpha\int_\Omega g'(v)\nabla v\cdot\nabla u\td x.
    \end{aligned}
  \end{equation}
  Fix $T>0$ and take $n$ sufficiently large that $t_n>T$. Multiplying \eqref{eq:modified-energy-balance} by $e^{\alpha t}$ and integrating over $[-T,0]$, we obtain
  \begin{equation}\label{eq:modified-energy-integrated-balance}
    \begin{aligned}
       & E_\alpha(u_n(0))
      +\int_{-T}^0\!e^{\alpha t}\left[
        \int_\Omega\left(g'(v_n)-\frac{3\alpha}{2}\right)|\nabla v_n|^2\td x
      +\frac\alpha2\|\Delta u_n\|^2\right]\td t                   \\
       & \quad=e^{-\alpha T}E_\alpha(u_n(-T))
      -\int_{-T}^0\!e^{\alpha t}\!\int_\Omega
      f'(u_n)\nabla u_n\cdot\nabla v_n\td x\td t                  \\
       & \qquad\quad-\alpha\int_{-T}^0\!e^{\alpha t}\!\int_\Omega
      f'(u_n)|\nabla u_n|^2\td x\td t
      +\alpha^2\int_{-T}^0\!e^{\alpha t}
      \langle\nabla u_n,\nabla v_n\rangle\td t                    \\
       & \qquad\quad-\alpha\int_{-T}^0\!e^{\alpha t}\!\int_\Omega
      g'(v_n)\nabla v_n\cdot\nabla u_n\td x\td t.
    \end{aligned}
  \end{equation}

  {\it (iii) Convergent terms and lower semicontinuity on a fixed interval.}
  For the fixed $T>0$ in \eqref{eq:modified-energy-integrated-balance}, \eqref{eq:compact-interpolation} gives $f'(u_n)\nabla u_n\to f'(u)\nabla u$ strongly in $L^2((-T,0)\times\Omega)^3$.
  Together with weak convergence of $\nabla v_n$, this proves convergence of the first source integral on the right of \eqref{eq:modified-energy-integrated-balance}.
  The second source integral and the mixed integral there converge as well, since $u_n\to u$ in $C([-T,0];L^\infty)\cap C([-T,0];H^1_0)$ and $\nabla v_n\rightharpoonup\nabla v$ in $L^2$.

  Since $g'-3\alpha/2$ is positive and satisfies a growth bound of the same form as $g'$, the lower semicontinuity argument in the proof
  of Lemma~\ref{lem:strong-continuity}, applied with $g'$ replaced by $g'-3\alpha/2$ and with the time weight $e^{\alpha t}$, yields
  \begin{equation}\label{eq:compact-dissipation-lower-semicontinuity}
    \int_{-T}^0\!\!e^{\alpha t}\!\int_\Omega
    \left(g'(v)-\frac{3\alpha}{2}\right)|\nabla v|^2\td x\td t\le\liminf_n\int_{-T}^0\!\!e^{\alpha t}\!\int_\Omega
    \left(g'(v_n)-\frac{3\alpha}{2}\right)|\nabla v_n|^2\td x\td t.
  \end{equation}
  The second dissipation integral on the left of \eqref{eq:modified-energy-integrated-balance}, namely $\frac\alpha2\int_{-T}^0 e^{\alpha t}\|\Delta u_n\|^2\td t$, is lower semicontinuous as well.

    {\it (iv) The damping cross term.}
  It remains to treat the last integral on the right of \eqref{eq:modified-energy-integrated-balance}.
  The growth bound gives $\sqrt{g'(v_n)}\in L^\infty(-T,0;L^3)$.
  Together with the spatial dissipation, truncation of $g$ yields
  \[
    \nabla g(v_n)=g'(v_n)\nabla v_n \quad\text{bounded in }L^2(-T,0;L^{6/5}(\Omega))^3.
  \]
  Together with the weak convergence of $g(v_n)$ in $L^2(-T,0;L^2(\Omega))$, this bound identifies its weak limit in $L^2(-T,0;W^{1,6/5}_0(\Omega))$ as $g(v)$.
  Since $\nabla u\in L^2(-T,0;L^6(\Omega))^3$, we may pair the weak gradient convergence with $e^{\alpha t}\nabla u$. Hence
  \begin{equation}\label{eq:compact-cross-decomposition}
    \begin{aligned}
        & \liminf_n\alpha\int_{-T}^0\!e^{\alpha t}\!\int_\Omega
      g'(v_n)\nabla v_n\cdot\nabla u_n\td x\td t
      -\alpha\int_{-T}^0\!e^{\alpha t}\!\int_\Omega
      g'(v)\nabla v\cdot\nabla u\td x\td t                      \\
      = & \liminf_n\alpha\int_{-T}^0\!e^{\alpha t}\!\int_\Omega
      g'(v_n)\nabla v_n\cdot(\nabla u_n-\nabla u)\td x\td t.
    \end{aligned}
  \end{equation}
  For each $\delta>0$, Young's inequality gives
  \begin{equation}\label{eq:dissipation-young}
    \begin{aligned}
      \alpha\left|\int_{-T}^0\!\!e^{\alpha t}\!\int_\Omega g'(v_n)\nabla v_n\cdot(\nabla u_n-\nabla u)\td x\td t\right|
      \le & \alpha\delta\int_{-T}^0\!\!e^{\alpha t}\!\int_\Omega
      g'(v_n)|\nabla v_n|^2\td x\td t                                 \\
          & +\alpha c(\delta)\int_{-T}^0\!\!e^{\alpha t}\!\int_\Omega
      g'(v_n)|\nabla u_n-\nabla u|^2\td x\td t.
    \end{aligned}
  \end{equation}
  For $n$ sufficiently large that $t_n>T$, split $[-T,0]$ into the intervals $[\max\{-T,-k-1\},-k]$, where $k=0,\ldots,\lceil T\rceil-1$.
  Each interval has length at most one, so by \eqref{eq:spatial-dissipation},
  \[
    \int_{\max\{-T,-k-1\}}^{-k}\!e^{\alpha t}\!\int_\Omega g'(v_n)|\nabla v_n|^2\td x\td t\le C_Me^{-\alpha k}.
  \]
  Summing these estimates gives
  \[
    \begin{aligned}
      \int_{-T}^0\!e^{\alpha t}\!\int_\Omega g'(v_n)|\nabla v_n|^2\td x\td t
       & =\sum_{k=0}^{\lceil T\rceil-1} \int_{\max\{-T,-k-1\}}^{-k}\!e^{\alpha t}\!\int_\Omega g'(v_n)|\nabla v_n|^2\td x\td t \\
       & \le C_M\sum_{k=0}^{\lceil T\rceil-1}e^{-\alpha k} \le\frac{C_M}{\alpha}.
    \end{aligned}
  \]
  The bound is independent of $T$ and $n$.
  For the last term in \eqref{eq:dissipation-young}, H\"older's inequality and \eqref{eq:damping-derivative-growth} give
  \begin{equation}\label{eq:compact-damping-holder-estimate}
    \begin{aligned}
      \int_\Omega g'(v_n)|\nabla u_n-\nabla u|^2\td x
       & \le C\|\nabla u_n-\nabla u\|^2+C\left(\int_\Omega g(v_n)v_n\td x\right)^{2/3}
      \|\nabla u_n-\nabla u\|_6^2                                                          \\
       & \le C\|\nabla u_n-\nabla u\|^2 +C_M\left(\int_\Omega g(v_n)v_n\td x\right)^{2/3}.
    \end{aligned}
  \end{equation}
  The total dissipation bound \eqref{eq:weak-energy-estimate} and H\"older's inequality yield
  \[
    \int_{-T}^0\!e^{\alpha t}\left(\int_\Omega g(v_n)v_n\td x\right)^{2/3}\td t
    \le\left(\int_{-T}^0\!e^{\alpha t}\!\int_\Omega g(v_n)v_n\td x\td t\right)^{2/3}
    \left(\int_{-T}^0 e^{\alpha t}\td t\right)^{1/3}\le C_M\alpha^{-1/3}.
  \]
  Since $u_n\to u$ in $C([-T,0];H^1_0(\Omega))$, it follows that
  \begin{equation}\label{eq:compact-cross-error}
    \limsup_n\alpha\left|\int_{-T}^0\!\!e^{\alpha t}\!\int_\Omega
    g'(v_n)\nabla v_n\cdot(\nabla u_n-\nabla u)\td x\td t\right|
    \le C_M\delta+C_Mc(\delta)\alpha^{2/3}.
  \end{equation}
  The constants on the right are independent of $T$, $\alpha$ and $n$.
  Applying \eqref{eq:compact-cross-error} to \eqref{eq:compact-cross-decomposition} and changing signs gives the upper bound needed for the negative damping integral in \eqref{eq:modified-energy-integrated-balance}:
  \[
    \limsup_n\left[-\alpha\int_{-T}^0\!e^{\alpha t}\!\int_\Omega
    g'(v_n)\nabla v_n\cdot\nabla u_n\td x\td t\right]\le-\alpha\int_{-T}^0\!e^{\alpha t}\!\int_\Omega
    g'(v)\nabla v\cdot\nabla u\td x\td t +C_M\delta+C_Mc(\delta)\alpha^{2/3}.
  \]

  {\it (v) The endpoint energy bound.}
  Taking the upper limit as $n\to\infty$ in \eqref{eq:modified-energy-integrated-balance}, using \eqref{eq:compact-dissipation-lower-semicontinuity}, the convergence statements in part (iii), and the damping estimate at the end of part (iv), we obtain
  \[
    \begin{aligned}
      \limsup_nE_\alpha(u_n(0))
      \le{} &
      e^{-\alpha T}\limsup_nE_\alpha(u_n(-T))-\int_{-T}^0 e^{\alpha t}\!\int_\Omega f'(u)\nabla u\cdot\nabla v \td x \td t \\
            & -\alpha\int_{-T}^0 e^{\alpha t}\!\int_\Omega f'(u)|\nabla u|^2 \td x \td t+\alpha^2\int_{-T}^0e^{\alpha t}
      \langle\nabla u,\nabla v\rangle \td t                                                                                \\
            & -\alpha\int_{-T}^0e^{\alpha t}\!\int_\Omega g'(v)\nabla v\cdot\nabla u \td x \td t                           \\
            & -\int_{-T}^0e^{\alpha t}\!\int_\Omega \left(g'(v)-\frac{3\alpha}{2}\right)|\nabla v|^2 \td x \td t
      -\frac{\alpha}{2}\int_{-T}^0e^{\alpha t}\|\Delta u\|^2 \td t                                                         \\
            & +C_M\delta+C_Mc(\delta)\alpha^{2/3}.
    \end{aligned}
  \]
  Comparing with the same identity \eqref{eq:modified-energy-integrated-balance} for the limiting trajectory $u$, we obtain
  \[
    \limsup_n E_\alpha(u_n(0)) \le E_\alpha(u(0))
    +e^{-\alpha T}\left[\limsup_n E_\alpha(u_n(-T))-E_\alpha(u(-T))\right]+C_M\delta+C_Mc(\delta)\alpha^{2/3}.
  \]
  Let $T\to\infty$ with $\alpha$ and $\delta$ fixed. The uniform bound on the energies at $-T$ gives
  \[
    \limsup_n E_\alpha(u_n(0)) \le E_\alpha(u(0))+C_M\delta+C_Mc(\delta)\alpha^{2/3}.
  \]
  Since the mixed terms $\langle\nabla u_n,\nabla v_n\rangle$ in $E_\alpha$ are uniformly bounded, letting first $\alpha\downarrow0$ with $\delta$ fixed and then $\delta\downarrow0$ yields
  \[
    \limsup_n E_\V(u_n(0))\le E_\V(u(0)).
  \]
  The force pairings $\langle\phi,\Delta u_n(0)\rangle$ converge by weak convergence. Subtracting these pairings gives the upper bound for the squared $\V$ norms.
  Weak lower semicontinuity gives the reverse lower bound, so the norms converge. Together with \eqref{eq:compact-weak-limit}, this proves
  \[
    S(t_n)z_n=(u_n(0),v_n(0))\longrightarrow(u(0),v(0)) \quad\text{strongly in }\V,
  \]
  which completes the proof.
\end{proof}

\section{Global attractor in the strong phase space}\label{sec:attractor}
We use asymptotic compactness and invariance to prove compactness and attraction of $\mr A$ in $\V$.
Recall that a global attractor for a continuous semigroup on a normed space $X$ is a compact invariant set which attracts every bounded subset of $X$.
Here attraction is measured by the Hausdorff semidistance
\[
  \operatorname{dist}_X(B,C)=\sup_{b\in B}\inf_{c\in C}\|b-c\|_X.
\]
The global attractor $\A$ in $\H$ is already known to be bounded in $\V$ by Theorem~\ref{thm:energy-attractor}.

\begin{thm}[Strong global attractor]\label{thm:strong-attractor}
  Assume that $\phi\in L^2(\Omega)$ and Assumptions {\rm({\bf G})} and {\rm({\bf F})} hold. Then the solution semigroup $\{S(t)\}_{t\ge0}$ associated with problem \eqref{eq:wave-equation} is continuous on $\V$ and possesses a global attractor in this space. This attractor coincides with the global attractor $\mr{A}$ in $\H$. In particular, $\mr{A}$ is compact in $\V$ and
  \begin{equation}\label{eq:strong-attraction}
    \lim_{t\to\infty}\operatorname{dist}_\V(S(t)B,\mr{A})=0 \qquad\text{for every bounded }B\subset\V.
  \end{equation}
\end{thm}
\begin{proof}
  The continuity of $S(t)$ on $\V$ follows from Lemma~\ref{lem:strong-continuity}. By Theorem~\ref{thm:energy-attractor}, $\mr{A}$ is invariant, closed
  in $\H$, and bounded in $\V$. For any sequence $z_n\in\mr{A}$, invariance supplies $y_n\in\mr{A}$
  with $z_n=S(n)y_n$. The sequence $y_n$ is bounded in $\V$, so Lemma~\ref{lem:asymptotic-compactness} gives a subsequence of $z_n$ converging in $\V$.
  The limit belongs to $\mr{A}$ because $\mr{A}$ is closed in $\H$. Hence $\mr{A}$ is compact in $\V$.

  To prove attraction in $\V$, suppose that \eqref{eq:strong-attraction} does not hold. Then there exist a bounded subset $B\subset\V$, a sequence $z_n\in B$, times $t_n\to\infty$ and $\delta>0$ such that
  $\operatorname{dist}_\V(S(t_n)z_n,\mr{A})\ge\delta$. Lemma~\ref{lem:asymptotic-compactness} supplies a subsequence converging in $\V$.
  By attraction in $\H$ and the closedness of $\mr A$, its limit belongs to $\mr A$, which is a contradiction.
  Therefore \eqref{eq:strong-attraction} holds, and $\mr{A}$ is the global attractor in $\V$.
\end{proof}

\end{document}